\documentclass[a4paper,11pt,twoside,reqno]{amsart}
\usepackage[T1]{fontenc}
\usepackage[utf8]{inputenc}
\usepackage{lmodern}
\usepackage{amsmath,amssymb,amsthm,mathtools,mathrsfs}
\usepackage{microtype}
\usepackage{geometry}
\usepackage{enumitem}
\usepackage{etoolbox}
\usepackage{booktabs,array,placeins,tabularx}
\usepackage{xcolor}
\usepackage[colorlinks=true,linkcolor=blue,citecolor=blue,urlcolor=blue]{hyperref}
\hypersetup{pdftitle={Symmetric Differentials and Cotangent Positivity on Algebraic Surfaces},pdfauthor={Frank Gounelas, Christian Liedtke, Wan-Yuan Xu}}
\setlist{nosep}
\newtheorem{theorem}{Theorem}[section]
\newtheorem{mainthm}{Theorem}

\newtheorem{proposition}[theorem]{Proposition}
\newtheorem{lemma}[theorem]{Lemma}
\newtheorem{corollary}[theorem]{Corollary}
\newtheorem{definition}[theorem]{Definition}
\theoremstyle{remark}

\newtheorem{remark}[theorem]{Remark}

\newcommand{\CC}{\mathbb C}
\newcommand{\OO}{\mathcal O}
\newcommand{\PP}{\mathbb P}
\newcommand{\Sym}{\operatorname{Sym}}
\newcommand{\length}{\operatorname{length}}
\newcommand{\gr}{\operatorname{gr}}
\newcommand{\Pic}{\operatorname{Pic}}
\newcommand{\Supp}{\operatorname{Supp}}
\newcommand{\Bl}{\operatorname{Bl}}
\newcommand{\ord}{\operatorname{ord}}
\newcommand{\Dcot}{D_{\Omega}}
\newcommand{\xic}{\xi_{\Omega}}
\allowdisplaybreaks[1]
\newcommand{\Z}{\mathbb Z}
\newcommand{\Spec}{\operatorname{Spec}}
\newcommand{\doilink}[1]{\href{https://doi.org/#1}{\texttt{doi:\detokenize{#1}}}}
\newcommand{\arxivlink}[1]{\href{https://arxiv.org/abs/#1}{\texttt{arXiv:\detokenize{#1}}}}
\newcommand{\hexagonlink}[1]{\href{https://hexagonmath.org/#1}{\texttt{hexagon:\detokenize{#1}}}}
\numberwithin{equation}{section}

\begin{document}
\title[Symmetric Differentials]{Symmetric Differentials and Cotangent Positivity on Algebraic Surfaces}

\author{Frank Gounelas}
\email{fgounelas@gmail.com}

\author{Christian Liedtke}
\address{TUM School of Computation, Information and Technology,
Department of Mathematics (M11), Technische Universität München,
Boltzmannstr.\ 3, 85748 Garching bei München, Germany}
\email{christian.liedtke@tum.de}

\author{Wan-Yuan Xu}
\address{Department of Mathematics, Shanghai Normal University, Shanghai, 200234, P.\ R.\ China}
\email{wanyuanxu@shnu.edu.cn}

\date{25 December 2026}

\begin{abstract}
Let $X$ be a smooth projective surface of Kodaira dimension $\kappa(X)\leq0$, over an algebraically closed field of arbitrary characteristic.
We prove that the graded algebra of symmetric differentials on $X$ is finitely generated and determine its transcendence degree.
We also show that $\Omega_X^1$ is big precisely when the minimal model of $X$ is an exceptional Enriques surface of hyperbolic type in characteristic two.
Finally we construct surfaces of Kodaira dimension one for which this algebra is not finitely generated, showing that our result is optimal.
\end{abstract}
\maketitle

\section{Introduction}\label{sec:introduction}

Let $X$ be a smooth projective variety over an algebraically closed field $k$, and let $\Omega_X^1$ be its sheaf of K\"ahler differentials.
Alongside the classical plurigenera, one can consider the less studied spaces of global symmetric differentials
$H^0(X,\Sym^m\Omega_X^1)$ and the graded algebra
\[
 R(X) \,:=\,\bigoplus_{m\geq0}H^0(X,\Sym^m\Omega_X^1).
\]
Following Sakai \cite{Sakai}, we associate to this algebra the \emph{Sakai dimension}
\[
 \sigma(X) \,:=\, \operatorname{trdeg}_k R(X) \,-\,\dim X.
\]
Here $\operatorname{trdeg}_k R(X)$ denotes the transcendence degree of its fraction field.
By the projective bundle formula, $R(X)$ is the section ring of the tautological line bundle $\OO(1)$ on $\PP(\Omega_X^1)$ (with the quotient convention).
If $R(X)\ne k$, then
\[
 \sigma(X)=\kappa(\PP(\Omega_X^1),\OO(1))+1-\dim X,
\]
where $\kappa(\PP(\Omega_X^1),\OO(1))$ is the Iitaka dimension of $\OO(1)$.
Thus, for surfaces, $-2\leq\sigma(X)\leq2$, with $\sigma(X)=-2$ if and only if $R(X)=k$
and $\sigma(X)=2$ if and only if $\Omega_X^1$ is big, that is, if $\OO(1)$ is big.

Both $R(X)$ and $\sigma(X)$ are birational invariants of smooth projective varieties.
The Sakai dimension can distinguish surfaces of the same Kodaira dimension.
For instance, over $\CC$, abelian and bielliptic surfaces have Sakai dimension zero, whereas K3 and Enriques surfaces have Sakai dimension $-2$.

Over $\CC$, symmetric differentials play an important role in hyperbolicity and topology.
Bogomolov \cite{Bogomolov} used big cotangent bundles to control curves of low genus on surfaces of general type,
and Brunebarbe--Klingler--Totaro \cite{BKT} constructed symmetric differentials from infinite-image linear representations of the fundamental group.
Kobayashi \cite{Kob80} proved that compact simply connected K\"ahler manifolds with $c_1=0$ carry no nonzero symmetric differentials of positive degree (see \cite{CG22} for an algebraic proof on K3 surfaces).

In characteristic two, the supersingular K3 surface of Artin invariant one has $\sigma(X)=-1$ \cite{GL}.
Even $\sigma(X)=2$ can occur in Kodaira dimension zero. Our first theorem classifies these surfaces.

\begin{mainthm}\label{thm:positivity}
Let $X$ be a smooth projective surface over an algebraically closed field with $\kappa(X)\leq0$.
Then $\Omega_X^1$ is big if and only if the minimal model of $X$ is an exceptional Enriques surface of hyperbolic type in characteristic two.
Equivalently, the minimal model is a classical or supersingular Enriques surface in characteristic two whose bi-conductrix is big.
\end{mainthm}

Here the exceptional Enriques surfaces are those of Ekedahl--Shepherd-Barron \cite{ESB}.
The types $T_{2,4,5}$ and $T_{2,3,7}$ are hyperbolic, and $T_{3,3,3}$ is parabolic.
We recall the definitions of these types and of the bi-conductrix in Section~\ref{sec:enriques}.

Unlike the canonical ring, the algebra of symmetric differentials need not be finitely generated, as Shepherd-Barron \cite{SB95} showed for surfaces of general type.
The next two theorems establish finite generation for $\kappa(X)\leq0$ in arbitrary characteristic and show that this bound is optimal.

\begin{mainthm}\label{thm:FGintro}
Let $X$ be a smooth projective surface over an algebraically closed field $k$. 
If $\kappa(X)\leq0$, then $R(X)$ is a finitely generated $k$-algebra.
\end{mainthm}

\begin{mainthm}\label{thm:counterexamples}
There exist smooth minimal projective surfaces over $\mathbb C$ with $\kappa(X)=1$ and with $\kappa(X)=2$ 
for which $R(X)$ is not finitely generated.
For $\kappa(X)=1$, there also exist such surfaces over any uncountable algebraically closed field of characteristic different from two.
\end{mainthm}

For Kodaira dimension two, the examples are those of Shepherd-Barron.
For Kodaira dimension one, our construction is based on the local extension criterion of H\"oring--Peternell \cite[Example~6.9]{HP} and Campana \cite[Lemma~7.3(1)]{Campana24} over $\CC$.
We give an algebraic argument in characteristic different from two and use a nontorsion line bundle to obstruct finite generation.

More generally, we obtain the following classification of the growth of symmetric differentials.

\begin{mainthm}\label{thm:sakai}
Let $X$ be a smooth projective surface with $\kappa(X)\leq0$ over an algebraically closed field of characteristic $p\geq0$.
Then the Sakai dimension of $X$ is given by Table~\ref{tab:sakai}, where the surface type refers to the unique minimal model when $\kappa(X)=0$
and to the birational ruling when $\kappa(X)=-\infty$.
\end{mainthm}

\begin{table}[htbp]
\centering\small
\begin{tabular}{@{}llcc@{}}
\toprule
$\kappa(X)$ & Surface type & $\operatorname{trdeg}_k R(X)$ & $\sigma(X)$\\
\midrule
$-\infty$ & Ruled over $C$ with $g(C)=0$ & 0 & $-2$\\
 & Ruled over $C$ with $g(C)=1$ & 1 & $-1$\\
 & Ruled over $C$ with $g(C)\geq2$ & 2 & 0\\
\midrule
$0$ & Abelian & 2 & 0\\
 & K3: $p=2$ and supersingular with $\sigma_0=1$ & 1 & $-1$\\
 & K3: all others & 0 & $-2$\\
 & Bielliptic & 2 & 0\\
 & Quasi-bielliptic & 3 & 1\\
 & Enriques: $p\ne2$ or $p=2$ and $\mu_2$ & 0 & $-2$\\
 & Enriques: $p=2$, nonordinary, non-exceptional & 1 & $-1$\\
 & Enriques: $p=2$, exceptional, parabolic & 3 & 1\\
 & Enriques: $p=2$, exceptional, hyperbolic & 4 & 2\\
\bottomrule
\end{tabular}
\medskip

\caption{The Sakai dimension for surfaces $X$ with $\kappa(X)\leq0$.}\label{tab:sakai}
\end{table}

In the table, $\sigma_0$ denotes the Artin invariant of a supersingular K3 surface.
A $\mu_2$-surface is an ordinary Enriques surface $S$ in characteristic two, with $\Pic^\tau_{S/k}\simeq\mu_2$, whereas
the nonordinary Enriques surfaces in characteristic two are the classical and supersingular ones.

In characteristic zero, the only possible Sakai dimensions for surfaces of nonpositive Kodaira dimension are $-2$, $-1$ and $0$.
By contrast, in characteristic two all five possible values $-2,-1,0,1,2$ already occur among surfaces of Kodaira dimension zero.

\medskip
\noindent\textbf{Relation to the companion article.}
With this work we are experimenting with a two-part format for publishing mathematics in an era of AI.
The longer companion manuscript \cite{Companion}, prepared with extensive AI assistance, contains the detailed local computations, explicit ring presentations and Hilbert series.
The present article focuses on the geometric ideas and the main arguments.
In particular, Theorems~\ref{thm:positivity} and~\ref{thm:counterexamples} are proved completely here, while for Theorems~\ref{thm:FGintro} and~\ref{thm:sakai} the local coordinate inputs from \cite{Companion} are isolated into four standalone lemmas (Lemmas~\ref{lem:local-nonex-input}, \ref{lem:normal-data}, \ref{lem:ss245-lift} and~\ref{lem:sp-input}).

\medskip
\noindent\textbf{Organisation.}
After generalities, we treat ruled, abelian, K3 and bielliptic surfaces and then establish the genus-one argument.
Section~\ref{sec:enriques} proves the positivity theorem and determines the Sakai dimensions of Enriques surfaces.
Section~\ref{sec:enriques-fg} completes the finite-generation argument in the hyperbolic cases.
Section~\ref{sec:counterexamples} treats positive Kodaira dimension.

\subsection*{Acknowledgements}
W.-Y.~Xu would like to thank Prof.\ Kang Zuo and Sheng-Li Tan for their help and encouragement over the years.
F.~Gounelas was supported by the European Research Council (ERC) under the European Union's Horizon 2020 research and innovation programme (ERC Synergy Grant No.\ 854361, HyperK).
C.~Liedtke was supported by a grant of access to OpenAI models through the ChatGPT for Academic Researchers program.
W.-Y.~Xu was supported by the NSF of China and the Natural Science Foundation of Shanghai (Pioneering Research Program: Grant No.\ 26YL1400400).

\subsection*{AI disclosure}
The authors contributed geometric ideas and approaches to the study of symmetric differentials.
ChatGPT carried out extensive local computations in the companion manuscript and assisted in developing and checking the arguments and in preparing the present shorter exposition.
An earlier version of the companion manuscript's appendix was prepared with the assistance of Pharos and Danus, two automated proof-search and verification systems. Gemini and Claude were also used to verify and arrange the text and references.

\section{Notation and background}\label{sec:preliminaries}

Throughout, $k$ denotes an algebraically closed field of characteristic $p\geq0$.
A variety over $k$ is an integral separated scheme of finite type over $k$.
A curve (respectively a surface) is a variety of dimension one (respectively two).
For a line bundle $L$ on $X$, we write
\[
 R(X,L):=\bigoplus_{m\geq0}H^0(X,L^{\otimes m})
\]
for its section ring. We also write $R_m(X)=H^0(X,\Sym^m\Omega_X^1)$ and $h_m(X)=\dim_k R_m(X)$.
For a torsion line bundle $L$, $\ord(L)$ denotes its order in $\Pic(X)$.
For a coherent sheaf $E$ on $X$, we use the quotient convention $\PP(E)=\operatorname{Proj}_X(\Sym^\bullet E)$, 
with projection $\pi:\PP(E)\to X$. 
We call $E$ big (respectively pseudoeffective) if its tautological line bundle is big (respectively pseudoeffective). 
We call $E$ $\mathbb Q$-effective if $H^0(X,\Sym^m E)\ne0$ for some $m>0$. 

We will use the Zariski--Fujita decomposition $D=P+N$ of a pseudoeffective $\mathbb Q$-divisor on a smooth projective surface, with 
$P$ nef, $N$ effective with negative-definite intersection matrix and $P\cdot C=0$ for each component $C$ of $N$. 
Then $D$ is big if and only if $P^2>0$ (see \cite[Theorem~2.1.7 and Corollary~2.1.8]{CDL}).
We will use the following criterion for the bigness of a vector bundle.

\begin{lemma}\label{lem:bigsub}
Let $X$ be a smooth projective variety over $k$ and $E$ a vector bundle of rank at least two, 
and suppose that a big line bundle $L$ admits an injective morphism
\[
L\longrightarrow E.
\]
Then $E$ is big. 
\end{lemma}
\begin{proof}
Let $\pi:\PP(E)\to X$ be the projection. The inclusion $L\hookrightarrow E$ gives a nonzero section of the relatively ample line bundle $M=\OO_{\PP(E)}(1)\otimes\pi^*L^{-1}$. 
By Kodaira's lemma we may write $c_1(L)\equiv A+G$ for $\mathbb Q$-divisors $A$ and $G$ with $A$ ample and $G$ effective.
For $n\gg0$, $c_1(M)+n\pi^*A$ is ample, and
\[
 c_1(\OO_{\PP(E)}(1))\equiv
 \tfrac1n(c_1(M)+n\pi^*A)+\pi^*G+(1-\tfrac1n)c_1(M).
\]
The right-hand side is the sum of an ample rational class and effective classes, hence is big.
\end{proof}

\begin{lemma}\label{lem:birational}
If $X$ and $X'$ are smooth projective varieties over $k$ that are birationally equivalent, then 
there exists an isomorphism of graded $k$-algebras 
$R(X)\simeq R(X')$.
\end{lemma}

In particular, the Sakai dimension and bigness of the cotangent bundle are birational invariants of smooth projective varieties. 
The Kodaira--Enriques classification in arbitrary characteristic \cite{Mu69,BM,BM77} (see also \cite{Lie09} for a survey) 
shows that a surface of Kodaira dimension $-\infty$ is birationally ruled over a smooth projective curve. 
A surface of Kodaira dimension zero has a unique minimal model, which is abelian, K3, Enriques, bielliptic or quasi-bielliptic. 

For the product-quotient surfaces we use descent along finite \'etale covers.

\begin{lemma}\label{qb:lem:etale-descent}
If $\pi:Y\to X$ is a finite \'etale torsor over $k$ under a constant finite group $\Gamma$,
with $X$ and $Y$ smooth projective varieties and with $p$ allowed to divide the order of $\Gamma$ when $p>0$, then
\begin{enumerate}
\item  $\Omega_Y^1\simeq\pi^*\Omega_X^1$.
\item There exists an isomorphism of graded $k$-algebras
$R(X)\simeq R(Y)^\Gamma$.
\end{enumerate}
\end{lemma}
\begin{proof}
The cotangent isomorphism follows from \'etaleness. 
Faithfully flat descent identifies sections of each symmetric power with the invariant sections on the cover, compatibly with multiplication.
\end{proof}

If a finite group $\Gamma$ acts by graded automorphisms on a finitely generated $k$-algebra $A$, 
then $A^\Gamma$ is finitely generated and $A$ is finite over $A^\Gamma$, even if $p$ divides $|\Gamma|$ (Noether's theorem):
each element $a$ of a finite generating set of $A$ is a root of $\prod_{\gamma\in\Gamma}(T-\gamma(a))\in A^\Gamma[T]$, so the coefficients of these polynomials generate a finitely generated subalgebra $B\subset A^\Gamma$ over which $A$, and hence $A^\Gamma$, is module-finite.
When $A$ is a domain, taking invariants therefore preserves transcendence degree.

\begin{lemma}\label{lem:divisorial}
Let $X$ be a normal projective variety over $k$ and let $L$ be a line bundle with a nonzero global section $e$. 
Write $H=\operatorname{div}(e)$. Then
\[
 R(X,L)\,=\,\bigoplus_{n\geq0}e^n\,\{f\in k(X):\operatorname{div}(f)+nH\geq0\},
\]
and this ring is integrally closed in $k(X)(e)$, where $e$ is regarded as an independent homogeneous variable of degree one.
\end{lemma}

For section rings of low Iitaka dimension we use Fujita's theorem \cite[Appendix]{Fuj81} (see also \cite[Corollary~4.12 and Remark~4.13]{CI20} in arbitrary characteristic).

\begin{lemma}\label{lem:low-iitaka}
Let $X$ be a normal projective variety over $k$ and let $L$ be a line bundle admitting a nonzero global section. 
If $\kappa(X,L)\leq1$, then $R(X,L)$ is finitely generated.
\end{lemma}

\section{Ruled, abelian, K3 and bielliptic surfaces}

\subsection{Ruled surfaces}\label{sec:ruled}

\begin{proposition}\label{prop:ruled}
Let $X$ be a smooth projective surface over $k$ with $\kappa(X)=-\infty$.
Then $X$ is birationally ruled over a smooth projective curve $C$, $R(X)$ is a finitely generated $k$-algebra, and
there exists an isomorphism 
\[
R(X)\,\simeq\,R(C)
\]
of graded $k$-algebras. 
In particular, we have
\[
\sigma(X)\,=\,
\left\{
\begin{array}{cl}
-2&\mbox{ if }g(C)=0,\\
-1&\mbox{ if }g(C)=1,\mbox{ and}\\
 0&\mbox{ if }g(C)\geq2.
\end{array}\right.
\]
\end{proposition}
\begin{proof}
By Lemma~\ref{lem:birational} we may assume $X=C\times\PP^1$. 
The cotangent bundle splits into the pullbacks of the cotangent bundles of the factors. 
In its symmetric powers, every summand of positive degree in the cotangent factor from $\PP^1$ has no global sections. 
Hence pullback identifies $R(X)$ with the canonical ring $R(C)$ of $C$. 
For $g(C)=0$ the ring is $k$, and for $g(C)=1$ it is a polynomial ring on one generator of degree one.
For $g(C)\geq2$, $\omega_C$ is ample, so its section ring is finitely generated and has transcendence degree two.
The stated values of $\sigma(X)$ follow.

\end{proof}

\subsection{Abelian surfaces}\label{sec:abelian}

\begin{proposition}\label{prop:abelian}
Let $X$ be an abelian surface over $k$. Then $R(X)$ is finitely generated. In fact, it is isomorphic as a graded $k$-algebra to the polynomial ring in two variables
\[
R(X)\,\simeq\,k[x,y]
\]
with its standard grading, that is, $\deg(x)=\deg(y)=1$.
In particular, we have $\sigma(X)=0$.
\end{proposition}
\begin{proof}
The translation-invariant one-forms trivialise the cotangent bundle, that is, $\Omega_X^1\simeq\OO_X^{\oplus2}$.
Since $H^0(X,\OO_X)=k$, the two invariant one-forms freely generate $R(X)$, that is, $R(X)\simeq k[x,y]$ as
a graded $k$-algebra of transcendence degree two.
\end{proof}

\subsection{K3 surfaces}\label{sec:k3}

\begin{proposition}\label{prop:k3}
Let $X$ be a K3 surface over $k$. Then $R(X)$ is finitely generated and its structure is given by the following table:

\begin{center}
\textup{\begin{tabular}{@{}lcc@{}}
\toprule
K3 surface & $R(X)$ & $\sigma(X)$\\
\midrule
$p=2$, supersingular with $\sigma_0=1$ & $k[u]$ & $-1$\\
All others & $k$ & $-2$\\
\bottomrule
\end{tabular}}
\end{center}

Here, $k[u]$ is graded by $\deg(u)=2$.
\end{proposition}

\begin{proof}
By \cite[Theorem~1.1]{GL}, all positive-degree symmetric differentials vanish except on the supersingular K3 surface
with Artin invariant $\sigma_0=1$ in characteristic $p=2$.
In that case $h_m(X)=1$ for even $m$ and $h_m(X)=0$ for odd $m$. 
If $0\ne u\in R_2(X)$, its powers are nonzero and span every nonzero homogeneous component. 
\end{proof}

\subsection{Bielliptic surfaces}\label{sec:bielliptic}

\begin{proposition}\label{prop:bielliptic-main}
Let $X$ be a bielliptic surface over $k$.
Then $R(X)$ is finitely generated, $\sigma(X)=0$, and there exists an isomorphism of graded $k$-algebras
\[
 R(X)\,\simeq\,k[u,v]
\]
where $\deg(u)=1$ and $\deg(v)$ is given as follows.
\begin{enumerate}
\item Except in type $(a3)$ in characteristic two, $\deg(v)=\ord(\omega_X)$ and $\Omega_X^1\simeq\OO_X\oplus\omega_X$.
\item In type $(a3)$ in characteristic two, $\deg(v)=2$ and $\Omega_X^1$ is a nonsplit extension of $\OO_X$ by $\OO_X$.
\end{enumerate}
\end{proposition}
\begin{proof}
By the classification, $X=(E\times F)/G$, where $E,F$ are elliptic curves, $G\subset E$ acts by translations on $E$ and faithfully on $F$,
and $F/G\simeq\PP^1$ \cite[\S3]{BM77}; see also \cite{Kroon,Boada}.

If $G$ is \'etale (all cases except type $(a3)$ in characteristic two), choose nonzero invariant differentials $\alpha$ on $E$ and $\beta$ on $F$.
Then $G$ fixes $\alpha$ and acts on $\beta$ by a character $\chi:G\to k^\times$.
We have a splitting $\Omega_X^1\simeq\OO_X\oplus\omega_X$, where $\ord(\omega_X)=\ord(\chi)$ since the only global units on $E\times F$ are constants.
Hence Lemma~\ref{qb:lem:etale-descent} gives $R(X)\simeq k[\alpha,\beta]^G=k[\alpha,\beta^r]$ with $r=\ord(\omega_X)$, proving~(1).

In the remaining case of type $(a3)$ in characteristic $p=2$, we have $G=\Z/2\Z\times\mu_2$, where $\mu_2$ acts by translations on both $E$ and $F$, while the generator of $\Z/2\Z$ acts on $E$ by a nonzero $2$-torsion translation and on $F$ by $[-1]$ (see \cite[Remark~4.6 and Section~5.1]{Martin}).
In particular, $E$ and $F$ are ordinary.
Quotienting by the diagonal $\mu_2\subset E\times F$ gives an abelian surface $Y=(E\times F)/\mu_2$ and a finite \'etale double cover $Y\to X$ with Galois group $H=\Z/2\Z$.
By Lemma~\ref{qb:lem:etale-descent}, $R(X)\simeq\Sym^\bullet(V)^H$ for $V=H^0(Y,\Omega_Y^1)$.
The generator $\sigma\in H$ acts on $Y$ as a translation composed with the group automorphism $\tau$ induced by $(1,[-1])$.
Let $\mu_{2,F}\subset F$ be the image of $\mu_2$ in $F$; then $\tau-1$ factors as
\[
 Y\xrightarrow{\rho}F/\mu_{2,F}\xrightarrow{-V_F}F\xhookrightarrow{\iota_F}Y,
\]
where $\rho$ is the smooth projection with kernel $E$, $\iota_F$ is the closed immersion of the second factor, and $V_F$ is the Verschiebung under the identification $F/\mu_{2,F}\simeq F^{(2)}$. The ordinarity of $F$ implies that $V_F$ is \'etale.
Hence $d(\tau-1)$ is nonzero. Its dual on $V$ is $\tau^*-1=\sigma^*-1$, since translations fix invariant differentials.
As $(\sigma^*-1)^2=0$, $V$ admits a basis $\alpha,\beta$ with $\sigma^*\alpha=\alpha$ and $\sigma^*\beta=\alpha+\beta$.
Setting $w=\beta^2+\alpha\beta$, the ring $k[\alpha,\beta]$ is free over $k[\alpha,w]$ with basis $1,\beta$, and taking $H$-invariants yields $R(X)\simeq k[\alpha,w]$ with $\deg(\alpha)=1$ and $\deg(w)=2$.
The $H$-stable line $k\alpha\subset V$ and quotient $V/k\alpha$ descend to an extension $0\to\OO_X\to\Omega_X^1\to\OO_X\to0$, which is nonsplit since $h^0(X,\Omega_X^1)=\dim_k V^H=1$.
This proves~(2), and in both cases $\sigma(X)=0$.
\end{proof}
\section{Genus-one fibrations and quasi-bielliptic surfaces}\label{sec:quasi-summary}\label{sec:quasi}

By the structure theorem, a quasi-bielliptic surface is of the form $X=(E\times C)/G$, where $E$ is an elliptic curve, 
$C$ is the rational cuspidal cubic, and $G\subset E$ acts by translations on $E$ and faithfully on $C$. The natural fibrations are
\[
 f:X\longrightarrow E/G,\qquad g:X\longrightarrow C/G\simeq\PP^1,
\]
where $f$ is quasi-elliptic and $g$ is elliptic (see \cite{BM} and \cite[Section~1]{Martin}).
We establish finite generation and compute the Sakai dimension from these genus-one fibrations, by a geometric argument that also applies to the parabolic exceptional Enriques surfaces (for the explicit graded algebras of quasi-bielliptic surfaces, see \cite[Appendix~A]{Companion}).

\begin{lemma}\label{lem:generic-fibre}
Let $K$ be a field of characteristic $p>0$, let $F$ be a proper geometrically integral regular curve of arithmetic genus one over $K$, 
and let $\mathcal E$ be a rank-two vector bundle fitting into an exact sequence
\[
 0\longrightarrow\OO_F\xrightarrow{e}\mathcal E\longrightarrow\OO_F\longrightarrow0.
\]
Then there is an isomorphism of graded $K$-algebras
\[
 \bigoplus_{n\geq0}H^0(F,\Sym^n\mathcal E)\simeq K[e,q],
\]
where $\deg(e)=1$. The degree of $q$ is one if the extension splits and $p$ otherwise. Moreover, $q$ can be chosen so that its image under $\Sym^{\deg(q)}\mathcal E\to\Sym^{\deg(q)}\OO_F=\OO_F$ is $1$.
\end{lemma}
\begin{proof}
Since $F$ is proper and geometrically integral and has arithmetic genus one, $H^0(F,\OO_F)=K$ and $\dim_K H^1(F,\OO_F)=1$. If the extension splits, the assertion follows from the symmetric-power decomposition of $\OO_F^{\oplus2}$. Otherwise choose an affine cover and local lifts $y_i$ of $1\in H^0(F,\OO_F)$ in the quotient, with $y_j-y_i=c_{ij}e$. The class $[c]$ is nonzero, and $(c_{ij}^p)$ represents an element of the same one-dimensional cohomology space, so $[c^p]=\lambda[c]$ for some $\lambda\in K$. Choosing functions $b_i$ with $c_{ij}^p-\lambda c_{ij}=b_i-b_j$, the tensors
\[
 q=y_i^p-\lambda e^{p-1}y_i+b_i e^p
\]
glue to a global symmetric tensor, monic of degree $p$ in $y_i$.

Write a nonzero symmetric $n$-tensor locally as a polynomial in $e,y_i$, and let $j$ be its degree in $y_i$, which does not depend on $i$. 
Its leading coefficient is a global function on $F$, hence a nonzero constant $a\in K$.
If $j>0$, comparison of the coefficients of $e^{n-j+1}y_i^{j-1}$ on overlaps, using the transition functions of the local lifts, shows that the cocycle $(ja c_{i\ell})$ must be a coboundary. 
Since $[c]\ne0$, this forces $p\mid j$. For such $j$, we can subtract $a e^{n-j}q^{j/p}$, and the result has smaller degree in $y_i$, so that induction proves generation. The monomials $e^{n-bp}q^b$ of degree $n$ have pairwise distinct degrees in $y_i$, so they are linearly independent. This proves the asserted polynomial presentation.
\end{proof}

\begin{lemma}\label{lem:tree-ring}
Let $W$ be a smooth projective surface over an algebraically closed field $k$ of characteristic $p>0$, and let $\Delta$ be an effective $\mathbb Q$-divisor. 
Assume that its support is contained in a simple normal crossing divisor whose components are smooth rational curves and whose dual graph is a forest (a disjoint union of trees).
Then the graded $k$-algebra
\[
 A:=\bigoplus_{n\geq0}H^0(W,\OO_W(\lfloor n\Delta\rfloor))
\]
is finitely generated.
\end{lemma}
\begin{proof}
Write $\Delta=P+N$ for its Zariski decomposition and choose a positive integer $d$ such that $dP$ and $dN$ are integral.
If $\Delta$ is not big, then $\kappa(W,d\Delta)\leq1$, so the section ring of $d\Delta$ is finitely generated by Lemma~\ref{lem:low-iitaka}.

Suppose now that $\Delta$ is big. Then $P$ is big and nef, and both $P$ and $N$ are effective with support contained in $\Supp(\Delta)$. The exceptional locus of the big nef bundle $\OO_W(dP)$ consists of the curves $C$ with $P\cdot C=0$. There are only finitely many: write a positive multiple of $P$ as the sum of an ample divisor and an effective divisor, and intersect with any such curve. Since $P$ is effective, any curve $C\not\subseteq\Supp(P)$ with $P\cdot C=0$ is disjoint from $\Supp(P)$.
The exceptional locus $\mathbb E(P)=\bigcup_{P\cdot C=0}C$ therefore decomposes as a disjoint union $E_1\sqcup E_2$, where $E_1\subseteq\Supp(P)$ is a forest of smooth rational curves and $E_2\cap\Supp(P)=\varnothing$.
The restriction $\OO_W(dP)|_{E_1}$ has degree zero on each component and is thus trivial on the forest $E_1$, while $\OO_W(dP)|_{E_2}$ is trivialised by the canonical section of $\OO_W(dP)$.
Hence $\OO_W(dP)|_{\mathbb E(P)}$ is trivial, so $dP$ is semiample by Keel's criterion \cite[Theorem~0.2]{Keel99}.
The Zariski decomposition identifies the section ring of $d\Delta$ with the finitely generated section ring of $dP$.

In either case, the $d$-th power of every homogeneous element of $A$ lies in the section ring of $d\Delta$, so $A$ is integral over this ring.
Since $A\subset k(W)[t]$, finiteness of integral closure completes the proof.
\end{proof}

\begin{proposition}\label{prop:vertical-form}
Let $X$ be a smooth projective surface over $k$ in characteristic $p>0$.
Let $f:X\to\PP^1$ be a fibration with geometrically integral regular generic fibre of arithmetic genus one. 
Suppose there exists a section $e\in H^0(X,\Omega_X^1)$ that restricts to a nowhere-zero section of $\Omega_X^1|_F$ on the generic fibre $F$
and whose divisor of zeros contains the support of some fibre.
Then $R(X)$ is a finitely generated $k$-algebra and $\sigma(X)=1$.
\end{proposition}
\begin{proof}
Put $K=k(\PP^1)$ and $V=\PP(\Omega_X^1)$, with projection $\pi:V\to X$.
By adjunction, $\det(\Omega_X^1|_F)\simeq\omega_F\simeq\OO_F$, so $e|_F$ exhibits $\Omega_X^1|_F$ as an extension of $\OO_F$ by itself.
By Lemma~\ref{lem:generic-fibre}, restriction to $F$ embeds $R(X)$ in the polynomial algebra $K[e,q]$.
Writing $d=\deg q$ and $z=q/e^d$, we thus have $R_n(X)\subset e^n K(z)$.

To test which of these rational sections are regular, consider the dominant rational map
\[
 (f\pi,z):V\dashrightarrow W_0=\PP^1\times\PP^1.
\]
Let $T\subset V\times W_0$ be the closure of the graph. The generic fibre of $T\to W_0$ is a curve, but a special fibre could contain a divisor.
To ensure that all fibres are one-dimensional, we modify the base.
By the flattening theorem \cite[Tag~081R]{Stacks}, there is a blow-up $W'\to W_0$ such that the strict transform of $T$ is flat over $W'$.
We resolve the rational map $W_0\dashrightarrow W'$ by a sequence of point blow-ups $W\to W_0$ \cite[Tag~0C5H]{Stacks}.
The resulting family over $W$ is still flat of relative dimension one.
Let $Y$ be its normalisation, with projections $\mu:Y\to V$ and $\psi:Y\to W$.
Since normalisation is finite, no divisor of $Y$ maps to a point of $W$.

Put $H=\operatorname{div}_Y(\mu^*e)$, viewing $e$ as a tautological section on $V$.
For each prime curve $A\subset W$, set
\[
 \delta_A=\min_{\Gamma\mapsto A}
 \frac{\operatorname{mult}_\Gamma H}{\operatorname{mult}_\Gamma(\psi^*A)},
 \qquad \Delta=\sum_A\delta_A A,
\]
where $\Gamma$ runs over the components of $\psi^*A$ dominating $A$.
Only finitely many $\delta_A$ are positive.
For $\varphi\in k(W)^\times=K(z)^\times$, regularity of $e^n\varphi$ can be tested on $Y$ since $\mu$ is proper birational and $V$ is normal.
Divisors dominating $W$ impose no condition, and those over $A$ give precisely $\ord_A(\varphi)+n\delta_A\geq0$. Hence
\begin{equation}\label{eq:parabolic-ring}
 R(X)=\bigoplus_{n\geq0}e^nH^0(W,\OO_W(\lfloor n\Delta\rfloor)).
\end{equation}

On the generic fibre of $f\pi$, the section $q$ restricts to $1$ along the zero divisor of $e$ by Lemma~\ref{lem:generic-fibre}.
Thus $z$ defines a morphism there with poles precisely along that divisor.
The only possible horizontal component of $\Delta$ is therefore the strict transform of the infinity section.
Together with finitely many fibres, including those under all blow-up centres, this section on $W_0$ forms a simple normal crossing tree of smooth rational curves.
Its reduced total transform is again such a tree, so Lemma~\ref{lem:tree-ring} gives finite generation.

Choose a coordinate $t$ on $\PP^1$ with pole at a point $o$ whose fibre is supported on the zero divisor of $e$.
After multiplying $q$ by a nonzero polynomial in $t$, we may assume that its only poles lie over $o$, so that
$e,e^Mt,e^Mq$ are global for $M\gg0$ and generate $K(e,q)$ as a field over $k$.
Thus $\sigma(X)=1$. Since these three tensors are algebraically independent and $e$ has degree one, their monomials give a quadratic lower bound for $h_m(X)$ in every sufficiently large degree.
\end{proof}

\begin{proposition}\label{qb:cor:sakai}
For every quasi-bielliptic surface $X$, the algebra $R(X)$ is finitely generated and $\sigma(X)=1$.
\end{proposition}
\begin{proof}
Let $\eta$ be a nonzero invariant differential on $E/G$ and put $e=f^*\eta$.
Since $X$ and $E/G$ are smooth, $e$ vanishes precisely where $f$ fails to be smooth.
After base change along $E\to E/G$, the fibration $f$ becomes the projection $E\times C\to E$.
Thus each closed fibre of $f$ is isomorphic to $C$, with $g$ restricting to the quotient map $C\to C/G$.
The cusp is the only point over its image, since the geometric fibres of the quotient are orbits and every automorphism of $C$ fixes the cusp.
Hence the zero locus of $e$ is set-theoretically the fibre of $g$ over the image of the cusp.
Proposition~\ref{prop:vertical-form} applied to $g$ gives the result.
\end{proof}

\section{Enriques surfaces}\label{sec:enriques}\label{sec:enriques-summary}

We study the remaining cases of Theorems~\ref{thm:positivity}, \ref{thm:FGintro} and~\ref{thm:sakai} by treating Enriques surfaces. 
An Enriques surface is a smooth minimal projective surface $S$ over $k$ with $\kappa(S)=0$ and $b_2(S)=10$ (see \cite[Definition~1.1.6]{CDL}).
Then $\chi(\OO_S)=1$ and $K_S\equiv0$ by \cite[Theorem~1.1.3]{CDL}, so Noether's formula gives $c_2(S)=12$. 
In characteristic different from two, $K_S$ is a nontrivial $2$-torsion class and the canonical double cover is an \'{e}tale cover by a K3 surface 
\cite[Theorem~1.1.8, Corollary~1.2.3, and Section~1.3]{CDL}. 
For the general theory and the characteristic-two classification we refer to \cite{BM,CDL,DK}.

\subsection{Enriques surfaces in characteristic two}
Let $S$ be an Enriques surface in characteristic $p=2$.
Throughout this section we write $\pi:\PP(\Omega_S^1)\to S$ for the projection and set $\xic=c_1(\OO_{\PP(\Omega_S^1)}(1))$.
In characteristic two there are three types of Enriques surfaces.
They may be described either by $H^1(S,\OO_S)$ and Frobenius or by the finite group scheme $\Pic^\tau_{S/k}$ \cite[Definitions~1.1.7 and~1.2.6]{CDL}.

\begin{definition}\label{def:types}
\upshape
Assume $p=2$.
\begin{enumerate}
\item $S$ is \textit{classical} if $h^1(S,\OO_S)=0$. Then $K_S\not\sim0$, $2K_S\sim0$, and $\Pic^\tau_{S/k}\simeq \Z/2\Z$.
\item $S$ is a \textit{$\mu_2$-surface} (also called ordinary) if $h^1(S,\OO_S)=1$ and Frobenius acts bijectively on $H^1(S,\OO_S)$. Then $K_S\sim0$ and $\Pic^\tau_{S/k}\simeq\mu_2$.
\item $S$ is \textit{supersingular} (or an $\alpha_2$-surface) if $h^1(S,\OO_S)=1$ and Frobenius acts as zero on $H^1(S,\OO_S)$. Then $K_S\sim0$ and $\Pic^\tau_{S/k}\simeq\alpha_2$.
\end{enumerate}
\end{definition}

The Cartier dual $G=(\Pic^\tau_{S/k})^D$ determines the canonical cover
\[
\pi_{\mathrm{can}}\,:\,X_{\mathrm{can}}\longrightarrow S.
\]
Thus $G\simeq\mu_2$ for a classical surface, $G\simeq\Z/2\Z$ for a $\mu_2$-surface, and $G\simeq\alpha_2$ for a supersingular surface. 
The cover is \'{e}tale in the $\mu_2$ case and purely inseparable in the classical and supersingular cases; see \cite[Section~1.3]{CDL}.

If $\pi_{\mathrm{can}}$ is not \'etale, the surface $X_{\mathrm{can}}$ is singular and may even be nonnormal.
Let 
\[
\nu\,:\,\widetilde{X}_{\mathrm{can}}\longrightarrow X_{\mathrm{can}}
\]
be the normalisation.
The \emph{conductrix} is the effective divisor $A$ on $S$ defined by
\[
 \OO_S(-A)=\mathrm{Ann}_{\OO_S}\bigl((\pi_{\mathrm{can}})_*\nu_*\OO_{\widetilde{X}_{\mathrm{can}}}/(\pi_{\mathrm{can}})_*\OO_{X_{\mathrm{can}}}\bigr).
\]
Set $B:=2A$, the \emph{bi-conductrix}.
Thus $A=0$ if and only if $X_{\mathrm{can}}$ is normal.

For a classical or supersingular surface, let $e$ be a nonzero global one-form, which is unique up to scalars by \cite[Corollary~1.4.9]{CDL}. 
Let $Z$ be the zero-dimensional scheme residual to the divisorial part of the zero scheme of $e$. 
We have the saturated exact sequence \cite[Proposition~1.3.8]{CDL}
\begin{equation}\label{eq:conductrix}
0\longrightarrow\OO_S(B)\longrightarrow\Omega_S^1\longrightarrow\mathcal J_Z\otimes\omega_S(-B)\longrightarrow0.
\end{equation}
The divisor of zeros of $e$ on $S$ is $B$.

If $A\ne0$, then \cite[Proposition~1.3.8]{CDL} gives
\begin{equation}\label{eq:Adata}
A^2=-2,\qquad B^2=-8,
\end{equation}
and shows that $A$ is numerically connected. Its components are $(-2)$-curves \cite[Proposition~2.8(2)--(3)]{ESB}.
The normalisation of the canonical cover is then a rational surface with either four singularities of type $A_1$ or one of type $D_4^{(0)}$.

\subsection{Exceptional Enriques surfaces}

A \emph{genus-one fibration} on $S$ is a surjective morphism
\[
f:S\longrightarrow\PP^1
\]
whose generic fibre is a geometrically integral regular curve of arithmetic genus one. It is called elliptic if the generic fibre is smooth and quasi-elliptic otherwise. A \emph{half-fibre} is an effective, numerically connected, nef divisor $F$ with $F^2=0$ and $\dim|F|=0$; by \cite[Proposition~2.2.8]{CDL}, $|2F|$ is then a genus-one pencil.

The following notion is due to Ekedahl--Shepherd-Barron \cite[Definition~2.6]{ESB}.

\begin{definition}\label{def:exceptional}
Let $S$ be a classical or supersingular surface in characteristic two with $A\ne0$. We call $S$ \emph{exceptional} if
\[
H^1(B,\OO_B)\ne0.
\]
Equivalently, $B$ contains a half-fibre of a genus-one fibration \cite[Proposition~2.8(5)]{ESB}.
\end{definition}

For a classical Enriques surface, this is equivalent to the existence of a nonzero global vector field \cite[Proposition~2.8(6)]{ESB}, which is the definition used in \cite[Definition~6.2.12]{DK}.

By \cite[Proposition~3.11(1)]{ESB}, for $A\ne0$ the surface $S$ is exceptional if and only if the intersection matrix of $\Gamma:=\Supp(A)$ is not negative definite. In particular, the support of every nonzero conductrix on a non-exceptional surface is negative definite.

To state the conductrix classification we fix the graph notation.

\begin{definition}\label{def:Tpqr}
Let $T_{p,q,r}$ be a star-shaped graph with one central vertex and three branches of lengths $p-1$, $q-1$, and $r-1$. Every vertex represents a $(-2)$-curve, adjacent vertices meet transversely once, and non-adjacent vertices are disjoint. A divisor supported on the graph is written
\[
(a;b_1,\dots,b_{p-1};c_1,\dots,c_{q-1};d_1,\dots,d_{r-1}),
\]
where $a$ is the coefficient of the central curve and the coefficients on each branch are listed starting at the centre. For $T_{2,q,r}$ we denote by $p_1$ the single curve in the first branch (corresponding to $b_1$).
\end{definition}

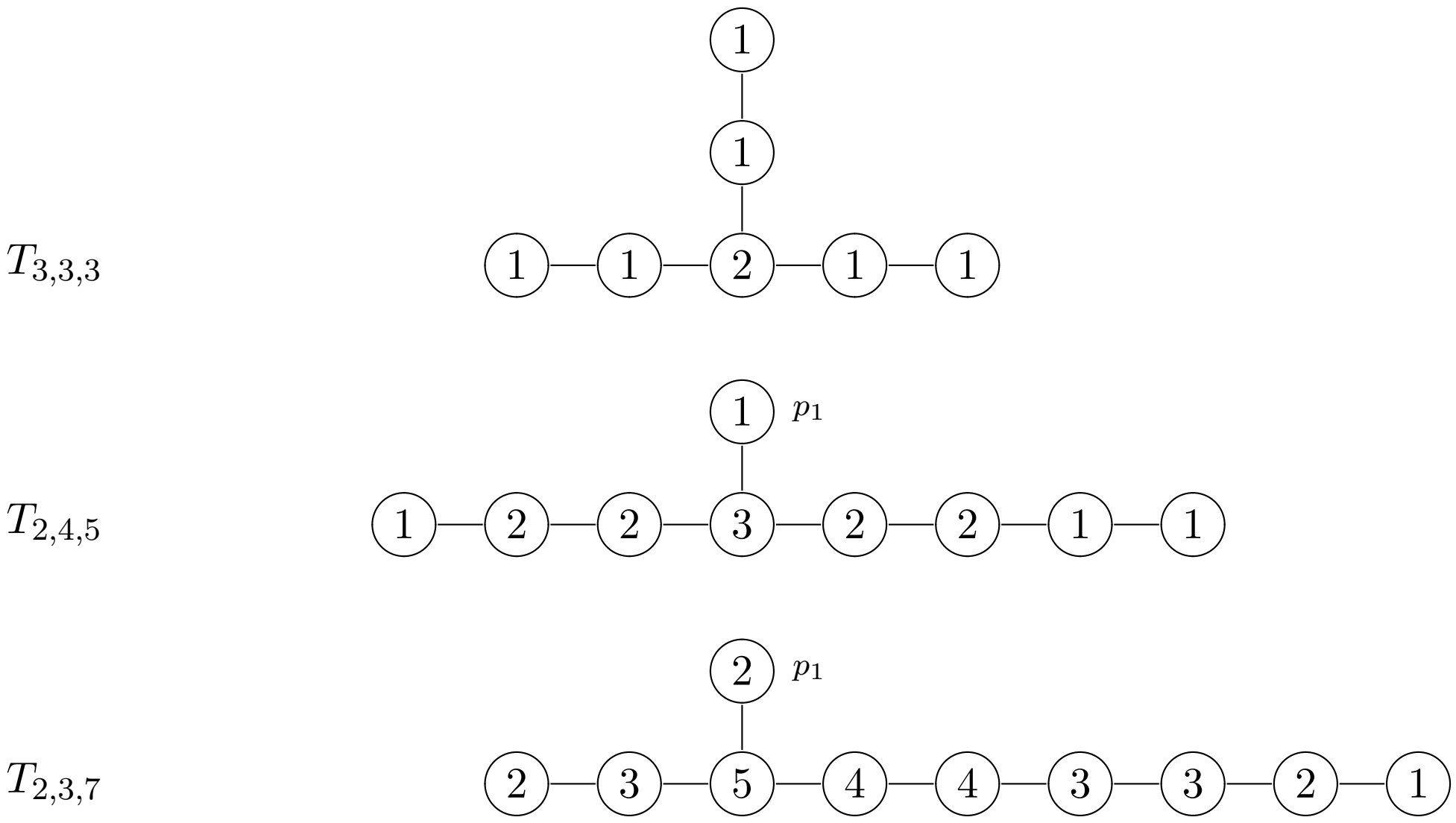
\begin{figure}[htbp]
\centering
\begingroup
\setlength{\unitlength}{1mm}
\begin{picture}(145,79)
  \put(15,53){\makebox(0,0){$T_{3,3,3}$}}
  \put(76,56){\line(0,1){4}}
  \put(76,66){\line(0,1){4}}
  \put(69,53){\line(1,0){4}}
  \put(59,53){\line(1,0){4}}
  \put(79,53){\line(1,0){4}}
  \put(89,53){\line(1,0){4}}
  \put(76,53){\circle{6}}\put(76,53){\makebox(0,0){$ 2 $}}
  \put(76,63){\circle{6}}\put(76,63){\makebox(0,0){$ 1 $}}
  \put(76,73){\circle{6}}\put(76,73){\makebox(0,0){$ 1 $}}
  \put(66,53){\circle{6}}\put(66,53){\makebox(0,0){$ 1 $}}
  \put(56,53){\circle{6}}\put(56,53){\makebox(0,0){$ 1 $}}
  \put(86,53){\circle{6}}\put(86,53){\makebox(0,0){$ 1 $}}
  \put(96,53){\circle{6}}\put(96,53){\makebox(0,0){$ 1 $}}
  \put(15,30){\makebox(0,0){$T_{2,4,5}$}}
  \put(76,33){\line(0,1){4}}
  \put(69,30){\line(1,0){4}}
  \put(59,30){\line(1,0){4}}
  \put(49,30){\line(1,0){4}}
  \put(79,30){\line(1,0){4}}
  \put(89,30){\line(1,0){4}}
  \put(99,30){\line(1,0){4}}
  \put(109,30){\line(1,0){4}}
  \put(76,30){\circle{6}}\put(76,30){\makebox(0,0){$ 3 $}}
  \put(76,40){\circle{6}}\put(76,40){\makebox(0,0){$ 1 $}}
  \put(80.5,40){\makebox(0,0)[l]{\scriptsize $p_1$}}
  \put(66,30){\circle{6}}\put(66,30){\makebox(0,0){$ 2 $}}
  \put(56,30){\circle{6}}\put(56,30){\makebox(0,0){$ 2 $}}
  \put(46,30){\circle{6}}\put(46,30){\makebox(0,0){$ 1 $}}
  \put(86,30){\circle{6}}\put(86,30){\makebox(0,0){$ 2 $}}
  \put(96,30){\circle{6}}\put(96,30){\makebox(0,0){$ 2 $}}
  \put(106,30){\circle{6}}\put(106,30){\makebox(0,0){$ 1 $}}
  \put(116,30){\circle{6}}\put(116,30){\makebox(0,0){$ 1 $}}
  \put(15,7){\makebox(0,0){$T_{2,3,7}$}}
  \put(76,10){\line(0,1){4}}
  \put(69,7){\line(1,0){4}}
  \put(59,7){\line(1,0){4}}
  \put(79,7){\line(1,0){4}}
  \put(89,7){\line(1,0){4}}
  \put(99,7){\line(1,0){4}}
  \put(109,7){\line(1,0){4}}
  \put(119,7){\line(1,0){4}}
  \put(129,7){\line(1,0){4}}
  \put(76,7){\circle{6}}\put(76,7){\makebox(0,0){$ 5 $}}
  \put(76,17){\circle{6}}\put(76,17){\makebox(0,0){$ 2 $}}
  \put(80.5,17){\makebox(0,0)[l]{\scriptsize $p_1$}}
  \put(66,7){\circle{6}}\put(66,7){\makebox(0,0){$ 3 $}}
  \put(56,7){\circle{6}}\put(56,7){\makebox(0,0){$ 2 $}}
  \put(86,7){\circle{6}}\put(86,7){\makebox(0,0){$ 4 $}}
  \put(96,7){\circle{6}}\put(96,7){\makebox(0,0){$ 4 $}}
  \put(106,7){\circle{6}}\put(106,7){\makebox(0,0){$ 3 $}}
  \put(116,7){\circle{6}}\put(116,7){\makebox(0,0){$ 3 $}}
  \put(126,7){\circle{6}}\put(126,7){\makebox(0,0){$ 2 $}}
  \put(136,7){\circle{6}}\put(136,7){\makebox(0,0){$ 1 $}}
\end{picture}
\endgroup
\caption{The exceptional conductrix configurations. Each vertex is a $(-2)$-curve, labelled by its multiplicity in $A$, with $p_1$ marked in the hyperbolic types.}
\label{fig:conductrix-graphs}
\end{figure}

In this notation, the exceptional conductrices are precisely the following three types \cite[Theorem~1.1(1)]{ESB}:
\begin{equation}\label{eq:threeA}
\begin{aligned}
T_{3,3,3}:&\quad A=(2;1,1;1,1;1,1),\\
T_{2,4,5}:&\quad A=(3;1;2,2,1;2,2,1,1),\\
T_{2,3,7}:&\quad A=(5;2;3,2;4,4,3,3,2,1).
\end{aligned}
\end{equation}
Figure~\ref{fig:conductrix-graphs} displays the three configurations with their conductrix multiplicities.

As in the introduction, we call $T_{3,3,3}$ the \emph{parabolic} type and $T_{2,4,5}$ and $T_{2,3,7}$ the \emph{hyperbolic} types, referring to the negative-semidefinite and indefinite intersection forms of the respective configurations.
The associated bi-conductrix is $B=2A$. For classical surfaces, the associated root-basis configurations are of types $T_{3,3,4}$, $T_{2,4,5}$, and $T_{2,3,7}$ by \cite[Theorem~1.4.10]{CDL}; the $T_{3,3,4}$ configuration corresponds to conductrix type $T_{3,3,3}$ by \cite[Corollary~4.3]{ESB} (see also \cite[Theorem~6.2.16]{DK}).

\subsection{Vanishing and nonvanishing}
We first recall when an Enriques surface admits a nonzero symmetric differential of positive degree.

\begin{proposition}\label{prop:GL}
Let $S$ be an Enriques surface over an algebraically closed field.
\begin{enumerate}
\item If $p\ne2$, then $h_m(S)=0$ for every $m\ge1$.
\item If $p=2$ and $S$ is a $\mu_2$-surface, then $h_m(S)=0$ for every $m\ge1$.
\item If $S$ is a classical or supersingular surface in characteristic two, then $h_m(S)\ge1$ for every $m\ge1$.
\end{enumerate}
\end{proposition}
\begin{proof}
This is proved in \cite[Proposition~11.3]{GL}.
\end{proof}

\subsection{The conductrix filtration}\label{sec:enriques-filtration}
\begin{lemma}\label{lem:Zgeneral}
Let $S$ be a classical or a supersingular surface in characteristic two, and let $B$ and $Z$ be defined by \eqref{eq:conductrix}. Then $Z$ is a zero-dimensional local complete intersection and $\mathcal J_Z$ is of linear type. Moreover,
\begin{equation}\label{eq:Zlength-general}
\length(Z)=12+B^2,
\end{equation}
by \cite[Proposition~1.3.8]{CDL}.
Consequently,
\[
\length(Z)=
\begin{cases}
12,&A=0,\\
4,&A\ne0,
\end{cases}
\]
and for every $i\ge1$,
\begin{equation}\label{eq:HSgeneral}
\length(\OO_S/\mathcal J_Z^i)=\length(Z)\binom{i+1}{2}.
\end{equation}
\end{lemma}

\begin{proof}
At a closed point $z\in Z$, trivialising \eqref{eq:conductrix} gives $0\to R\to R^2\to\mathcal J_{Z,z}\to0$ over the two-dimensional regular local ring $R=\OO_{S,z}$. The ideal is primary to the maximal ideal and generated by two elements, hence is generated by a regular sequence. Such an ideal is of linear type (\cite[Corollary~5.5.6]{SwansonHuneke}); its associated graded algebra is the symmetric algebra of its conormal module (\cite[Tag~00LN]{Stacks}). In particular $\mathcal J_Z^j/\mathcal J_Z^{j+1}$ is locally free of rank $j+1$ over $\OO_Z$. Summation gives \eqref{eq:HSgeneral}, and the two values of $\length(Z)$ follow from \eqref{eq:Zlength-general} and \eqref{eq:Adata}.
\end{proof}

\subsection{The symmetric-power filtration}\label{sec:enriques-symfiltration}

\begin{theorem}\label{thm:exactfiltration-new}
Let $S$ be a classical or supersingular Enriques surface in characteristic two.
For every $m\ge0$, the bundle $\Sym^m\Omega_S^1$ has a filtration whose graded pieces are
\[
\gr_i\Sym^m\Omega_S^1
\simeq \mathcal J_Z^i\otimes\omega_S^i((m-2i)B),
\qquad0\le i\le m.
\]
If $B\ne0$ and $m>0$, the pieces with $2i\ge m$ have no global sections. If $B=0$, all pieces with $i>0$ have no global sections. In particular, for $B\ne0$ and $m>0$,
\begin{equation}\label{eq:upper-new}
h_m(S)\le\sum_{0\le i\le\lfloor(m-1)/2\rfloor}
h^0\bigl(S,\mathcal J_Z^i\otimes\omega_S^i((m-2i)B)\bigr).
\end{equation}
\end{theorem}

\begin{proof}
Write $L=\OO_S(B)$ and $Q=\mathcal J_Z\otimes\omega_S(-B)$. Let $F_i$ be the image of multiplication $L^{m-i}\otimes\Sym^i\Omega_S^1\to\Sym^m\Omega_S^1$, and set $F_{-1}=0$. Locally this is multiplication by a power of the nonzero linear form defining $L$ in the symmetric algebra of a free module. Cancelling that power and using right exactness of the symmetric algebra gives
\[
 F_i/F_{i-1}\simeq L^{m-i}\otimes\Sym^i Q
 \simeq\mathcal J_Z^i\otimes\omega_S^i((m-2i)B),
\]
where the last isomorphism uses Lemma~\ref{lem:Zgeneral}.
If $B\ne0$ and $2i>m$, the line bundle $\omega_S^i((m-2i)B)$ has negative degree with respect to any ample divisor.
If $i>0$ and $(m-2i)B=0$, any nonzero section of the numerically trivial bundle $\omega_S^i$ is nowhere vanishing, so it cannot vanish on $Z\ne\varnothing$.
This also treats $B=0$. Taking sections of the filtration proves the bound.
\end{proof}

The inclusion $\OO_S(B)\hookrightarrow\Omega_S^1$ and the universal quotient $\pi^*\Omega_S^1\twoheadrightarrow\OO_{\PP(\Omega_S^1)}(1)$ define a section of
\[
\OO_{\PP(\Omega_S^1)}(1)\otimes\pi^*\OO_S(-B).
\]
Let $\Dcot\sim\xic-\pi^*B$ be its zero divisor. 

\subsection{Positivity of the cotangent bundle}\label{sec:enriques-positivity}

For a divisor
\[
D=(a;b_1,\ldots,b_{p-1};c_1,\ldots,c_{q-1};d_1,\ldots,d_{r-1})
\]
supported on a $T_{p,q,r}$-configuration, every component is a $(-2)$-curve and adjacent vertices meet once. Hence for a vertex $C_v$ with coefficient $d_v$,
\begin{equation}\label{eq:graphintersect-new}
D\cdot C_v=-2d_v+\sum_{w\sim v}d_w.
\end{equation}
We apply this formula to $B=2A$ for the three conductrices $A$ listed in \eqref{eq:threeA}.

\begin{proposition}\label{prop:zariski}
For the three exceptional bi-conductrices $B=2A$, the Zariski decompositions $B=P+N$ are as follows.

For $T_{3,3,3}$,
\[
\begin{aligned}
B&=(4;2,2;2,2;2,2),\\
P&=(3;2,1;2,1;2,1),\\
N&=(1;0,1;0,1;0,1),
\end{aligned}
\qquad P^2=0.
\]

For $T_{2,4,5}$,
\[
\begin{aligned}
B&=(6;2;4,4,2;4,4,2,2),\\
P&=\frac19(40;18;30,20,10;32,24,16,8),\\
N&=\frac19(14;0;6,16,8;4,12,2,10),
\end{aligned}
\qquad P^2=\frac89.
\]

For $T_{2,3,7}$,
\[
\begin{aligned}
B&=(10;4;6,4;8,8,6,6,4,2),\\
P&=\frac15(42;20;28,14;36,30,24,18,12,6),\\
N&=\frac15(8;0;2,6;4,10,6,12,8,4),
\end{aligned}
\qquad P^2=\frac85.
\]
\end{proposition}

\begin{proof}
The vectors in the statement satisfy $B=P+N$, with $P,N\geq0$. Formula \eqref{eq:graphintersect-new} gives the following intersection vectors in the displayed graph order (with all unlisted entries zero):
\begin{center}
\begin{tabular}{lccc}
\toprule
Type&nonzero intersection of $P$&$\operatorname{Supp}(N)$&$P^2=P\cdot B$\\
\midrule
$T_{3,3,3}$&none&four disjoint $(-2)$-curves&$0$\\
$T_{2,4,5}$&$P\cdot p_1=4/9$&$A_8$&$8/9$\\
$T_{2,3,7}$&$P\cdot p_1=2/5$&$A_9$&$8/5$\\
\bottomrule
\end{tabular}
\end{center}
Thus $P$ is nef on $\Supp(B)$, and also on all other curves because it is effective. The support of $N$ is negative definite and $P\cdot N=0$, proving the stated Zariski decompositions.
\end{proof}
\begin{proposition}\label{prop:big-iff-B}
Let $S$ be a classical or a supersingular surface in characteristic two with $B\ne0$. Then $\Omega_S^1$ is big if and only if $B$ is big.
If $B$ is not big, then $h_m(S)=O(m^2)$.
\end{proposition}
\begin{proof}
If $B$ is big, the inclusion $\OO_S(B)\hookrightarrow\Omega_S^1$ and Lemma~\ref{lem:bigsub} show that $\Omega_S^1$ is big.
Conversely, assume that $B$ is not big. Since $B$ is effective on a surface, $0\le\kappa(B)\le1$. The standard growth estimate for the Iitaka dimension \cite{LazarsfeldI} gives
\[
 h^0(S,\OO_S(lB))=O(l).
\]
The canonical bundle is trivial in the supersingular case and $2$-torsion in the classical case. Thus the same estimate holds after twisting by any power of $\omega_S$: for the only nontrivial twist, if $0\ne s\in H^0(S,\omega_S(lB))$, multiplication by $s$ injects this space into $H^0(S,\OO_S(2lB))$. Using $\mathcal J_Z^i\subset\OO_S$ in \eqref{eq:upper-new}, each summand is therefore $O(m)$, and there are $O(m)$ summands. Hence
\[
h_m(S)=O(m^2),
\]
which excludes bigness of $\Omega_S^1$.
\end{proof}

\begin{corollary}\label{prop:exceptional-big}
The cotangent bundle is big in the two hyperbolic exceptional types.
\end{corollary}
\begin{proof}
Combine Propositions~\ref{prop:zariski} and~\ref{prop:big-iff-B}.
\end{proof}

For a smooth complex projective variety $X$, bigness of $\Omega_X^1$ implies bigness of $K_X$.
Indeed, Kodaira's lemma on $\PP(\Omega_X^1)$ gives a nonzero map from an ample line bundle into a symmetric power of $\Omega_X^1$.
In characteristic zero this symmetric power embeds in the corresponding tensor power, so the claim follows from Campana--P\u{a}un \cite[Theorem~7.11]{CP}.
In characteristic $p=2$ or $3$, this implication already fails in Kodaira dimension one.
Mukai's quasi-elliptic surfaces \cite[Propositions~2.3, 2.7 and equation~(20)]{Mukai} admit an inclusion $\OO_X(pD)\hookrightarrow\Omega_X^1$ with $D$ ample, so $\Omega_X^1$ is big by Lemma~\ref{lem:bigsub}.

Corollary~\ref{prop:exceptional-big} gives examples in Kodaira dimension zero.
Salomonsson's supersingular Enriques surfaces with configurations $\widetilde E_7+R$ and $\widetilde E_8+R$ \cite[Theorems~1 and~2(iii)]{Salomonsson} realise the two hyperbolic types by \cite[Corollary~4.3]{ESB}. On these surfaces
\[
 \kappa(S)=0,\qquad K_S\sim0,\qquad \Omega_S^1\text{ is big}.
\]
In both hyperbolic types the rank-one torsion-free quotient in \eqref{eq:conductrix} has negative degree with respect to every ample divisor.
This also illustrates the failure of Miyaoka's generic semipositivity theorem \cite{Miy87} in positive characteristic (see \cite{Langer15}).

\subsection{The Sakai dimension in the non-exceptional cases}\label{sec:nonex-exact}
Throughout this subsection, $S$ is a classical or supersingular non-exceptional Enriques surface in characteristic two.
When $A\ne0$, the conductrix has negative-definite support by \cite[Proposition~3.11(1)]{ESB}.
Thus every positive multiple of $B=2A$ is fixed, so $h^0(S,\OO_S(lB))=1$ for all $l>0$.
The same upper bound holds for $\omega_S^i(lB)$: if a nonzero section exists, multiplying by that section embeds the space into $H^0(S,\OO_S(2lB))$.
Consequently each term of \eqref{eq:upper-new} is at most one. Thus $h_m(S)=O(m)$, and $R(S)$ is finitely generated by Lemma~\ref{lem:low-iitaka}. We now determine the algebra itself, proving $R(S)=k[e]$.

\begin{corollary}\label{cor:A0exact}
Assume $A=B=0$. Then for every $m\ge1$, $h_m(S)=1$.
If $0\ne e\in H^0(S,\Omega_S^1)$, then $R_m(S)$ is spanned by $e^m$, and
\[
\bigoplus_{m\ge0}H^0(S,\Sym^m\Omega_S^1)=k[e].
\]
\end{corollary}

\begin{proof}
By Theorem~\ref{thm:exactfiltration-new} only the zero-index piece contributes to global sections, and that piece is $\OO_S$. The section $e^m$ spans it.
\end{proof}

\begin{corollary}\label{cor:nonex-off-support}
Assume that $A\ne0$ and that $S$ is non-exceptional. If $\Supp(Z)\not\subseteq\Supp(B)$, then $R(S)=k[e]$ and $\sigma(S)=-1$.
\end{corollary}
\begin{proof}
For $l>0$, the square of a nonzero section of $\omega_S^i(lB)$ has divisor $2lB$ since $\omega_S^{2i}\simeq\OO_S$ and $|2lB|=\{2lB\}$. Thus the section itself has divisor $lB$. It cannot vanish at a point of $Z$ outside $\Supp(B)$. It follows that
\[
 H^0(S,\mathcal J_Z^i\otimes\omega_S^i((m-2i)B))=0
 \qquad(i>0,\ m>2i).
\]
The indices with $m\leq2i$ have no sections by Theorem~\ref{thm:exactfiltration-new}. Thus the only contribution to global sections comes from the filtration piece of index zero, spanned by $e^m$, in each degree $m$. This proves the assertion.
\end{proof}

\begin{lemma}\label{lem:nonex-minimal}
Assume $A\ne0$ has negative-definite support and $\Supp(Z)\subseteq\Supp(A)$.
Put $U=S\setminus\Supp(A)$ and let $q$ be the order of $\omega_S$.
Choose an affine open cover $(U_i)$ of $U$, frames $(e,w_i)$ of $\Omega_U^1$ on $U_i$ and a trivialisation $\tau$ of $\omega_S^{\otimes q}$. Set
\[
 z_i=\frac{\tau}{(e\wedge w_i)^q}\left(\frac{w_i}{e}\right)^q,
 \qquad \alpha=[z_j-z_i]\in H^1(U,\OO_U).
\]
If $R(S)\ne k[e]$, then
$\alpha,F(\alpha),F^2(\alpha),\ldots$ are linearly dependent over $k$, where $F$ denotes absolute Frobenius on $H^1(U,\OO_U)$.
\end{lemma}
\begin{proof}
Since $e$ is nowhere zero on $U$, the ratios $w_i/e$ are local fibre coordinates on $\pi^{-1}(U)\setminus\Dcot$ (see Subsection~\ref{sec:enriques-symfiltration}).
As $q=1$ or $2$, a change of frame $w_j=aw_i+be$ gives $c_{ij}:=z_j-z_i=\frac{\tau}{(e\wedge w_i)^q}(b/a)^q$, so $\alpha$ is well defined.

Rigidity of the multiples of $B$ gives $H^0(U,\OO_U)=k$.
For $s\in R_m(S)\setminus ke^m$, the function $(s/e^m)^q$ is locally polynomial in $z_i$ and nonconstant.
Among all global functions on $\pi^{-1}(U)\setminus\Dcot$ that are locally polynomial in the $z_i$, choose one of least positive degree $d$ in these variables and write it as $f_i(z_i)$ over $U_i$.

On $U_i\cap U_j$ we have the polynomial identity $f_j(X+c_{ij})=f_i(X)$.
Substituting first $X=z_i+T$ and then $X=z_i$ and subtracting gives
\[
 f_j(z_j+T)-f_j(z_j)=f_i(z_i+T)-f_i(z_i).
\]
For each $r$, the coefficients of $T^r$ agree on overlaps and define a global function on $\pi^{-1}(U)\setminus\Dcot$.
For $1\le r\le d$, the binomial expansion shows that this coefficient has degree at most $d-r$ in $z_i$.
By minimality of $d$ it is independent of $z_i$, so it lies in $H^0(U,\OO_U)=k$.
The difference is therefore a single polynomial $Q(T)\in k[T]$.
Translating twice shows that $Q$ is additive, and setting $z_i=0$ gives $f_i(T)=Q(T)+f_i(0)$.
Thus $Q\ne0$, and on overlaps
\[
 Q(c_{ij})=f_i(0)-f_j(0).
\]
Writing $Q(T)=\sum_r a_rT^{2^r}$ gives $\sum_r a_rF^r(\alpha)=0$.
\end{proof}

\begin{lemma}[{\cite[Lemmas~5.17--5.22]{Companion}}]\label{lem:local-nonex-input}
In the setting of Lemma~\ref{lem:nonex-minimal}, if $S$ is non-exceptional, the classes $\alpha,F(\alpha),F^2(\alpha),\ldots$ are linearly independent over $k$.
\end{lemma}
Any linear relation persists under restriction and pullback since Frobenius commutes with both.
Contracting the negative-definite support of $A$ gives a rational double point $x\in\overline S$.
The condition $\Supp(Z)\subseteq\Supp(A)$ leaves only type $A_5$ in the classical case and types $A_1$, $A_3$, $A_4$, $E_6$ and $E_8$ in the supersingular case.
On the punctured formal neighbourhood $U_x=\Spec\widehat{\OO}_{\overline S,x}\setminus\{x\}$ one uses
\[
 H^1(U_x,\OO_{U_x})\simeq H^2_{\mathfrak m_x}(\widehat{\OO}_{\overline S,x}).
\]
In most cases a frame for the reflexive cotangent sheaf, possibly after passing to a finite cover that is \'etale over $U_x$, rules out any nonzero relation among the Frobenius iterates of $\alpha$.
For Artin's $E_8^3$ singularity one computes the Frobenius action on local cohomology directly.
Type $E_8^0$ is excluded because local exactness of $e$ forces higher vanishing along the exceptional configuration than $\operatorname{div}(e)=B$ allows.

\begin{proposition}\label{prop:nonex-exact}
Let $S$ be a classical or supersingular non-exceptional Enriques surface in characteristic two. Then $R(S)=k[e]$, with $\deg(e)=1$. In particular $h_m(S)=1$ for every $m\geq0$ and $\sigma(S)=-1$.
\end{proposition}

\begin{proof}
The cases $A=0$ and $\Supp(Z)\not\subseteq\Supp(A)$ follow from Corollaries~\ref{cor:A0exact} and~\ref{cor:nonex-off-support}.
In the remaining case Lemmas~\ref{lem:nonex-minimal} and~\ref{lem:local-nonex-input} give $R(S)=k[e]$.
\end{proof}

\subsection{The exceptional cases}
\begin{corollary}\label{cor:T333-growth}
If $S$ has exceptional conductrix type $T_{3,3,3}$, then $R(S)$ is finitely generated, $\sigma(S)=1$ and $h_m(S)=\Theta(m^2)$. In particular, $\Omega_S^1$ is not big.
\end{corollary}
\begin{proof}
By Proposition~\ref{prop:zariski}, the positive part $P$ of $B$ is the primitive integral isotropic divisor of the affine $E_6$ configuration. It is a half-fibre (\cite[Theorem~3.15(1)]{ESB}), and $|2P|$ defines a genus-one pencil. Every component of $B$ is orthogonal to $P$ and is therefore vertical. The form $e$ in \eqref{eq:conductrix} restricts to a nowhere-zero section of $\Omega_S^1|_F$ on the generic fibre $F$, and its divisor of zeros contains the support of the fibre $2P$.
Proposition~\ref{prop:vertical-form} gives finite generation and $\sigma(S)=1$. The monomial count at the end of its proof gives a quadratic lower bound for $h_m(S)$ in every sufficiently large degree. The upper bound follows from Proposition~\ref{prop:big-iff-B}, since $B$ is not big.
\end{proof}

\begin{proof}[Proof of Theorem~\ref{thm:positivity}]
By birational invariance and the classification, the preceding sections exclude bigness in the ruled, abelian, K3, bielliptic and quasi-bielliptic cases. Proposition~\ref{prop:GL} handles the vanishing cases of Enriques surfaces; for $B=0$ the conductrix filtration gives $h_m(S)=1$, while a nonzero non-exceptional conductrix has negative-definite support and hence is not big. Proposition~\ref{prop:big-iff-B} handles the latter case and reduces the exceptional cases to the Zariski decomposition in Proposition~\ref{prop:zariski}. Its positive part has positive square precisely for the two hyperbolic types. This proves both equivalences, without the local input of Lemma~\ref{lem:local-nonex-input}.
\end{proof}

\section{Finite generation in the hyperbolic cases}\label{sec:enriques-fg}

Recall that $B=2A$ is the bi-conductrix of $S$ and $P$ is the positive part of its Zariski decomposition $B=P+N$.
In both hyperbolic types the short branch $p_1$ (see Definition~\ref{def:Tpqr} and Figure~\ref{fig:conductrix-graphs}) is the only component of $B$ on which $P$ has positive degree.
The remaining components form a chain orthogonal to $P$, of type $A_9$ for $T_{2,3,7}$ and $A_8$ for $T_{2,4,5}$ (Proposition~\ref{prop:zariski}).
In three cases the valuation at $p_1$ suffices to determine $R(S)$ by normalisation.
In the other two we use a filtration adapted to the geometry of the surface.

Each type occurs in both classical and supersingular families.
In the classical $T_{2,4,5}$ family we distinguish two strata according to the second half-fibre of Salomonsson's quasi-elliptic model \cite[Theorem~1 and Section~2]{Salomonsson} (see also \cite[Appendix~C]{Companion}).
It is irreducible in the generic stratum and has two components in the special stratum.

\begin{table}[htbp]
\centering
\small
\begin{tabular}{@{}lll@{}}
\toprule
Exceptional stratum & Method & Reference\\
\midrule
$T_{3,3,3}$ (both families) & Genus-one fibration & Cor.~\ref{cor:T333-growth}\\
$T_{2,3,7}$ (both families) & Normalisation at $p_1$ & Prop.~\ref{prop:fg237}\\
$T_{2,4,5}$ (generic classical) & Normalisation at $p_1$ & Prop.~\ref{prop:fg237}\\
$T_{2,4,5}$ (supersingular) & Zariski decomposition & Prop.~\ref{prop:fg245ss}\\
$T_{2,4,5}$ (special classical) & Restriction to two branches & Prop.~\ref{prop:fg245sp}\\
\bottomrule
\end{tabular}
\caption{Finite generation for exceptional Enriques surfaces.}
\label{tab:exceptional-fg-methods}
\end{table}

Let $e$ be the global one-form fixed before \eqref{eq:conductrix}.
As in Lemma~\ref{lem:divisorial}, we regard $e$ as a variable of degree one and put $L=k(\PP(\Omega_S^1))(e)$.
Then $R(S)$ is integrally closed in $L$.
We first explain how to recover $R(S)$ from its localisation at $e$ and a single valuation.

\begin{lemma}\label{lem:normalisation-criterion}
Let $P_0=k[e,A_1,A_2,A_3]\subset R(S)$ be a polynomial algebra on homogeneous tensors and put $K=\operatorname{Frac}P_0$.
Suppose $L/K$ is finite and $R(S)[e^{-1}]$ is integral over $P_0[e^{-1}]$.
If the $(e)$-adic valuation of $K$ has a unique extension to $L$ and this extension is nonnegative on $R(S)$, then $R(S)$ is the integral closure of $P_0$ in $L$.
\end{lemma}
\begin{proof}
By uniqueness, the extension valuation ring is the integral closure of $(P_0)_{(e)}$ in $L$.
Thus each $x\in R(S)$ is integral over both $(P_0)_{(e)}$ and $P_0[e^{-1}]$.
Both rings are normal, so the coefficients of the minimal polynomial of $x$ over $K$ lie in their intersection, which is $P_0$.
Conversely, $R(S)$ is integrally closed in $L$.
\end{proof}

Let $v$ be the valuation of $L$ given on symmetric tensors by the minimum order of their coefficients along $p_1$ in a local frame of $\Omega_S^1$.
It is nonnegative on $R(S)$, and $v(e)$ is the multiplicity of $p_1$ in $B$.

\begin{lemma}[{\cite[proofs of Propositions~5.30 and~5.35]{Companion}}]\label{lem:normal-data}
In each case below there are homogeneous tensors $A_1,A_2,A_3\in R(S)$ such that $v(A_i)=0$ for all $i$ and their residues are algebraically independent.
Put $P_0=k[e,A_1,A_2,A_3]$ and $K=\operatorname{Frac}P_0$.
Then $R(S)[e^{-1}]$ is integral over $P_0[e^{-1}]$ and the following bounds hold, where $f_v$ is the degree of the residue field of $v$ over $k(\overline A_1,\overline A_2,\overline A_3)$.
\[
\begin{array}{l|c|c|c|c}
\text{type} & (\deg A_1,\deg A_2,\deg A_3)&
\text{bound on }[L:K]&v(e)& f_v\\\hline
T_{2,3,7}\text{ (both families)}&(3,7,7)&96&4&24\\
T_{2,4,5}\text{ (generic classical)}&(2,19,9)&112&2&56
\end{array}
\]
\end{lemma}
\begin{proof}
The affine and residue field computations use the local charts in \cite[Appendix~C]{Companion}.
For instance, in type $T_{2,3,7}$ the residue field is $k(\varepsilon,\chi,\omega)$ and the three residues are, up to constants,
$\varepsilon^3,\varepsilon^7\chi^4,\varepsilon^7\omega^2$.
Their exponent matrix has determinant $24$, giving $f_v=24$.
\end{proof}

\begin{proposition}\label{prop:fg237}
In the cases of Lemma~\ref{lem:normal-data}, $R(S)$ is the normalisation of $P_0$ in $L$.
It is finite over $P_0$ of rank $96$ in type $T_{2,3,7}$ and $112$ in generic classical type $T_{2,4,5}$.
\end{proposition}
\begin{proof}
The independence of the residues prevents cancellation of the lowest power of $e$ in any polynomial in $e,A_1,A_2,A_3$.
Thus $P_0$ is polynomial and $v$ restricts to $v(e)$ times the $(e)$-adic valuation on $K$.
In both rows of the table the fundamental inequality
\[
 v(e)f_v\leq [L:K]
\]
is an equality, so there is no other extension.
Lemma~\ref{lem:normalisation-criterion} and finiteness of normalisation give the result.
\end{proof}

In the two remaining cases of type $T_{2,4,5}$ we use filtrations of $R(S)$. In the supersingular case we take $F_jR_n(S)=H^0(S,F_j)$, where $F_j$ is the $j$-th term of the conductrix filtration of $\Sym^n\Omega_S^1$ defined in the proof of Theorem~\ref{thm:exactfiltration-new}.
In the special classical case we take $F_jR_n(S)=V_{n,j}$ from Lemma~\ref{lem:sp-input} below.
Both filtrations are increasing, multiplicative and finite in each degree.

The \emph{symbol} of a tensor in $F_jR_n(S)\setminus F_{j-1}R_n(S)$ is its class modulo $F_{j-1}R_n(S)$.
To prove finite generation it suffices to find finitely many symbols generating a subalgebra $A$ over which $\gr R(S)$ is finite.
Indeed, adjoining homogeneous module generators gives algebra generators of $\gr R(S)$.
Lift these generators to $R(S)$. Subtracting a polynomial in the lifts with the same symbol lowers the filtration index, so induction gives the result.

Since $A$ is Noetherian, it suffices to embed $\gr R(S)$ into a finite $A$-module.
If a quotient is already finite over $A$, we need only do this for the kernel.

\subsection{Supersingular type \texorpdfstring{$T_{2,4,5}$}{T(2,4,5)}}

Since $\omega_S\simeq\OO_S$, Theorem~\ref{thm:exactfiltration-new} gives
\[
 \gr_j R_n(S)\hookrightarrow H^0(S,\mathcal J_Z^j(mB)),\qquad m=n-2j.
\]
We therefore grade symbols by $(m,j)$, recording the multiple of $B$ and the power of $\mathcal J_Z$.

To study these symbols we contract the $A_8$ chain supporting the negative part of $B$ (Proposition~\ref{prop:zariski}).
The only component of the conductrix that survives the contraction is $p_1$.

\begin{lemma}[{\cite[Lemma~5.38 and the proof of Proposition~5.39]{Companion}}]\label{lem:ss245-lift}
There is a normal projective surface $W$ with $\mathbb Q$-Cartier curves $C,E$ and a $\mathbb Q$-divisor $L\sim_{\mathbb Q}2C+10E$ such that, in sufficiently divisible bidegrees, the symbols embed multiplicatively into
\[
 H^0(W,D(m,j)),\qquad D(m,j)=mL-18jE.
\]
Write $H=D(5,2)\sim_{\mathbb Q}10C+14E$.
Then $C^2<0$, $H$ is nef, $H\cdot C=0$ and $H\cdot E>0$.
The symbols contain base-point-free systems on positive multiples of $L$ and $H$, and a section of bidegree $(9a,5a)$ with divisor $18aC$ for some $a>0$.
\end{lemma}
\begin{proof}
Let $g:S\to Y$ contract the $A_8$ chain to $o$.
A neighbourhood of $o$ is a quotient $V/\mu_9$ with $V$ smooth and the quotient map \'etale away from $o$ \cite[Appendix~C]{Companion}.
The pullback of the conductrix inclusion \eqref{eq:conductrix} extends across the point over $o$ to a $\mu_9$-equivariant saturated inclusion $\mathcal L\hookrightarrow\Omega_V^1$.
Let $\mathfrak a$ be the ideal of its residual zeros. We blow up $\mathfrak a$ and take the quotient by $\mu_9$.
Gluing this quotient to $Y\setminus\{o\}$ gives a surface $W_0$ with normalisation $W$.

Write $C$ for the strict transform of $g(p_1)$ on $W$, $E$ for the exceptional curve and $L$ for the pullback of $g_*B=2g(p_1)$.
On $V$ a symbol of bidegree $(m,j)$ is an invariant section of $\mathfrak a^j\mathcal L^m$.
On the normalisation of $\Bl_{\mathfrak a}V$, the ideal $\mathfrak a$ vanishes to order $18$ along the exceptional curve, on which $\mu_9$ acts generically freely \cite[Appendix~C]{Companion}.
Thus in sufficiently divisible bidegrees the symbols descend to sections of $mL-18jE$ on $W$.
The same calculation gives $L\sim_{\mathbb Q}2C+10E$ and
\[
 (C^2,C\cdot E,E^2)=\tfrac1{81}(-7,5,-1).
\]
Since $9g_*B$ is ample and Cartier, the pullback of $|9r\,g_*B|$ to $W$ is base-point-free for $r\gg0$, and its sections are symbols of bidegree $(9r,0)$.

To obtain a base-point-free system on a multiple of $H$, we first determine its null locus.
Since $H\sim_{\mathbb Q}10C+14E$ and the intersections above give $H\cdot C=0$ and $H\cdot E>0$, we see that $H$ is big and nef.
Any null curve other than $C$ would be disjoint from both $C$ and $E$, hence orthogonal to $L$.
This is impossible since $L$ is the pullback of an ample class on $Y$ and $E$ is the only curve contracted by $W\to Y$.

For the lifting argument we need sections on $W_0$ itself.
A positive multiple of $H$ is the pullback of a line bundle $M$ on $W_0$, whose only null curve is therefore the image $C_0$ of $C$.
The local calculation also supplies a section of $M$ whose restriction to $C_0$ is nonzero.
Since $\deg(M|_{C_0})=0$, this section trivialises $M|_{C_0}$, and Keel's criterion \cite[Theorem~0.2]{Keel99} gives a globally generated power of $M$.
By \cite[Lemma~5.38]{Companion}, the pullbacks of its generators become symbols after taking a common Frobenius power.
They still have no common zero on $W$, giving the required base-point-free system.
The same lifting argument gives a symbol from a positive power of the section with divisor $18C$.
\end{proof}

\begin{proposition}\label{prop:fg245ss}
The supersingular ring of type $T_{2,4,5}$ is finitely generated.
\end{proposition}
\begin{proof}
Let $A\subseteq\gr R(S)$ be the algebra generated by the two base-point-free systems of Lemma~\ref{lem:ss245-lift} and the symbol $t$ with divisor $18aC$.
We will show that every nonzero homogeneous symbol $s$ is integral over $A$.
It suffices to do this for a sufficiently divisible power of $s$, so we may regard $s$ as a section of $D(m,j)$ on $W$.

Since $H$ is nef, intersecting $D(m,j)\sim_{\mathbb Q}2mC+(10m-18j)E$ with $H$ gives $5m\ge9j$.
The Zariski decomposition of $D(m,j)$ depends on the sign of
\[
 D(m,j)\cdot C=\frac{4m-10j}{9}.
\]

If $2m\ge5j$, then $D(m,j)$ is nef since
\[
 2D(m,j)=(2m-5j)L+jH.
\]
After replacing $s$ by a further power, we can therefore multiply sections from the two systems in $A$ to obtain a base-point-free system $V$ in the same bidegree as $s$.
For the corresponding divisor $D$, the morphism $\phi$ defined by $V$ satisfies $\OO_W(D)=\phi^*\OO(1)$.
The projection formula and Serre's theorem applied to $\phi_*\OO_W$ then show that the section ring of $D$ is finite over the algebra generated by $V$.
In particular, every section of $D$ is integral over $A$.

If $2m<5j$, the negative part is supported on $C$. Indeed,
\[
 7D(m,j)\sim_{\mathbb Q}(5m-9j)H+18(5j-2m)C,
\]
where $H\cdot C=0$ and $C^2<0$.
Since $\operatorname{div}(t)=18aC$, after taking a further power we may regard $s$ as a section of $bH+c\operatorname{div}(t)$ for some integers $b\ge0$ and $c>0$.
Every such section vanishes along $C$ to order at least $18ac$.
Indeed, writing $\operatorname{div}(s)=\ell C+D'$ with $C\not\subseteq\Supp(D')$ and intersecting with $C$ gives
\[
 18ac\,C^2=\ell C^2+D'\cdot C\ge \ell C^2,
\]
so $\ell\ge18ac$ since $C^2<0$.
Thus $s/t^c$ is a regular section of $bH$, integral over $A$ by the preceding argument.
As $t\in A$, this proves integrality of $s$ as well.

Finally, trivialising the graded pieces of Theorem~\ref{thm:exactfiltration-new} at the generic point and recording the bidegree with two variables $u,v$ embeds $\gr R(S)$ in $k(S)(u,v)$.
Finiteness of integral closure in a finitely generated field now makes $\gr R(S)$ a finite $A$-module and
lifting generators through the filtration proves the claim.
\end{proof}

\subsection{Special classical type \texorpdfstring{$T_{2,4,5}$}{T(2,4,5)}}

We return to Salomonsson's quasi-elliptic model from the beginning of Section~\ref{sec:enriques-fg}.
In the special stratum the second half-fibre has two components.
To test regularity along both components we use an \emph{affine modification}, a chart of a blow-up described in \cite[Lemma~5.41]{Companion}.
Filtering by the power $h$ of the denominator in this chart, one reads off the symbol by restricting the numerator to the two branches of the boundary and dividing out a common factor.
The resulting bounds have a simple interpretation in terms of powers of the ideal $(x,y)$.

\begin{lemma}[{\cite[Lemmas~5.40--5.42 and the proof of Proposition~5.43]{Companion}}]\label{lem:sp-input}
There is an exhaustive multiplicative filtration $V_{n,h}$ of $R_n(S)$ with $V_{n,-1}=0$.
Write $G=\gr R(S)$ and $G_{n,h}=V_{n,h}/V_{n,h-1}$.
There are six tensors whose symbols have bidegrees
\[
 (1,0),\quad (2,0),\quad (9,0),\quad (9,0),\quad (19,5),\quad (37,5),
\]
and $\bigoplus_n G_{n,0}$ is finite over the algebra generated by the first four symbols.

Restriction to the two branches gives two algebra homomorphisms $G\to k[v,x,y,T]$ that are jointly injective on the ideal $I=\bigoplus_{n\ge0,\,h>0}G_{n,h}$.
On either branch the image of $G_{n,h}$ for $h>0$ is contained in the span of the monomials
\[
 v^{10n-29h-9d-45g}x^dy^gT^h,\qquad
 d+g\ge h,\quad 9d+45g+29h\le10n,\quad d,g\ge0.
\]
The six symbols have images on each branch
\[
 v^{10},\quad v^2x^2,\quad v^{90}+b^2x^{10}+b^2v^{36}x^6,\quad
 y^2,\quad (xT)^5,\quad (yT)^5
\]
for some $b\ne0$.
\end{lemma}
\begin{proof}
On each branch the divided restrictions are polynomials in $s,r$ vanishing to order at least $h$ at the origin and of weighted degree at most $10n-29h$ for weights $9,45$.
Substituting $s=x/v^9$, $r=y/v^{45}$ and multiplying by $v^{10n-29h}T^h$ gives the displayed formulas.
This preserves products and records both $n$ and $h$.
\end{proof}

\begin{proposition}\label{prop:fg245sp}
The special classical ring of type $T_{2,4,5}$ is finitely generated.
\end{proposition}
\begin{proof}
The inequalities in Lemma~\ref{lem:sp-input} imply $38h\le10n$ for every nonzero graded piece, so the filtration is finite in each degree.
Let $A\subset G$ be generated by the six symbols of the lemma.
Since $G/I$ is finite over $A$, it suffices to prove that $I$ is finite over $A$.

On each branch the condition $d+g\ge h$ lets us pair every factor $T$ with an $x$ or a $y$.
Thus the two restrictions embed $I$ as an $A$-module into two copies of
\[
 k[v,x,y,xT,yT].
\]
Each copy is finite over the image of $A$.
Indeed, $v,y,xT,yT$ have positive powers in the image.
After adjoining $v$, the third symbol gives a monic equation of degree ten for $x$ upon division by $b^2$.
Hence $I$ is finite over $A$, as required.
\end{proof}

\subsection{Completion of the classification}

\begin{corollary}\label{cor:enriques-fg}
The algebra $R(S)$ is finitely generated for every Enriques surface.
\end{corollary}
\begin{proof}
Propositions~\ref{prop:GL} and~\ref{prop:nonex-exact} cover the non-exceptional cases.
For the exceptional cases see Table~\ref{tab:exceptional-fg-methods}.
\end{proof}

\begin{proof}[Proof of Theorems~\ref{thm:FGintro} and~\ref{thm:sakai}]
By birational invariance and the classification it suffices to consider ruled surfaces and minimal surfaces of Kodaira dimension zero.
Propositions~\ref{prop:ruled}, \ref{prop:abelian}, \ref{prop:k3}, \ref{prop:bielliptic-main} and~\ref{qb:cor:sakai} give both assertions outside the Enriques case.
For Enriques surfaces finite generation follows from Corollary~\ref{cor:enriques-fg}.
The values of $\sigma(S)$ in Table~\ref{tab:sakai} follow from Propositions~\ref{prop:GL} and~\ref{prop:nonex-exact} in the non-exceptional cases and Corollaries~\ref{cor:T333-growth} and~\ref{prop:exceptional-big} in the parabolic and hyperbolic cases, respectively.
\end{proof}

\section{Non-finite generation in positive Kodaira dimension}\label{sec:counterexamples}

The case $\kappa(X)=2$ of Theorem~\ref{thm:counterexamples} is due to Shepherd-Barron \cite{SB95}.
He proved that $R(X)$ is not finitely generated for quotients $X=(\mathbb D\times\mathbb D)/\Gamma$ of the bidisc by torsion-free irreducible cocompact lattices $\Gamma\subset\operatorname{Aut}(\mathbb D)\times\operatorname{Aut}(\mathbb D)$.
The product hyperbolic metric induces a metric of positive curvature on $\omega_X$, so $X$ is projective with ample canonical bundle.

It remains to treat Kodaira dimension one, where to our knowledge non-finite generation has not previously been noted explicitly, even over $\CC$.
We construct isotrivial elliptic surfaces by resolving the quotient of a product of curves by a diagonal involution.
For a symmetric differential of degree $m$ to extend, each coefficient must vanish to order at least $m$ along the ramification divisor of the double cover.
Over $\CC$ this calculation goes back to the example of Sakai revisited in \cite[Example~6.9]{HP} and the extension criterion in \cite[Lemma~7.3(1)]{Campana24}.
We give an algebraic argument and compute the full ring.

\begin{proposition}\label{prop:double-quotient-ring}
Assume $\operatorname{char} k\ne 2$. Let $C$ be a smooth projective curve,
$L$ a line bundle on $C$, and $D\in |L^2|$ a nonempty reduced divisor.
Let $\rho:C'\to C$ be the double cover defined by $L$ and $D$, with involution $\iota$.
Given an elliptic curve $E$, let $X$ be the minimal resolution of
\[
 Y=(C'\times E)/\langle\tau\rangle,\qquad \tau=(\iota,[-1]).
\]
Then there is an isomorphism of bigraded algebras
\[
 R(X)\,\simeq\,
 \bigoplus_{a,b\geq0}
 H^0(C,\omega_C^a\otimes L^{-b}),
\]
where the total degree is $a+b$.
\end{proposition}

\begin{proof}
Fix a nonzero translation-invariant differential $\theta$ on $E$ and let $B$ be the ramification divisor of $\rho$.
Since the quotient map is \'etale away from finitely many points and tensors extend across these points on $C'\times E$, pullback identifies $R_m(X)$ with the $\tau$-invariant tensors
\[
 \alpha=\sum_{a+b=m}\alpha_{a,b}\theta^b,\qquad
 \alpha_{a,b}\in H^0(C',\omega_{C'}^a)
\]
that descend to regular tensors at the generic points of the exceptional curves.

At a fixed point choose anti-invariant local parameters $s,x$ on the two factors and write
$\alpha_{m-b,b}=f_b(s)(ds)^{m-b}$ and $\theta=u(x)\,dx$ with $u$ a unit.
In the chart $t=s^2$, $z=x/s$ of the resolution of the $A_1$-singularity we have
\[
 ds=\frac{dt}{2s},\qquad dx=\frac{z\,dt+2t\,dz}{2s}.
\]
Thus the coefficient of $(dt)^m$ in $\alpha$ is
\[
 \frac{1}{(2s)^m}\sum_{b=0}^m f_b(s)u(sz)^b z^b.
\]
The terms of lowest $s$-order cannot cancel since their leading coefficients are nonzero multiples of distinct powers of $z$.
Hence regularity forces $s^m\mid f_b$ for every $b$.
Conversely, this divisibility clears all denominators, and $\tau$-invariance makes the resulting coefficients even in $s$, hence regular in $t$.

We may therefore take invariants separately in each bidegree, imposing vanishing along $mB$ on $\alpha_{a,b}$. Since $m=a+b$, Riemann--Hurwitz gives
\[
 \omega_{C'}^a(-mB)
 \simeq \rho^*\omega_C^a\otimes\OO_{C'}(-bB)
 \simeq \rho^*(\omega_C^a\otimes L^{-b}).
\]
Since $s$ generates $\OO_{C'}(-B)$, the sign $(-1)^b$ in the second isomorphism cancels that on $\theta^b$.
Taking invariants gives the claimed isomorphism, compatibly with multiplication.
\end{proof}

\begin{corollary}\label{prop:kappa1}
In Proposition~\ref{prop:double-quotient-ring}, suppose $C$ has genus $g\geq2$
and $L=\omega_C\otimes P$ for some $P\in\Pic^0(C)$ of infinite order.
Then 
\begin{enumerate}
\item $X$ is a minimal projective surface of Kodaira dimension one.
\item The elliptic fibration $f:X\to C$ is isotrivial with $4g-4$ singular fibres,
all of type $I_0^*$. 
\item The Sakai dimension of $X$ is one and $R(X)$ is not finitely generated.
\end{enumerate}
\end{corollary}
\begin{proof}
Projection to $C$ gives an elliptic fibration with a section induced by the origin of $E$.
The smooth fibres are isomorphic to $E$. Over each of the $4g-4$ branch points, the fibre consists of $E/[-1]\simeq\PP^1$ with multiplicity two and the four exceptional $(-2)$-curves with multiplicity one, by the local description in the proof of Proposition~\ref{prop:double-quotient-ring}.
Intersecting with the fibre gives self-intersection $-2$ for the central component, hence the fibre has type $I_0^*$.

The double cover formula $\omega_{C'}\simeq\rho^*(\omega_C\otimes L)$ introduces a sign under $\iota$, cancelled by the sign on $\theta$.
Indeed, in the coordinates above, $dt\wedge\theta/s=2\,ds\wedge\theta$ is an invariant local generator on the product.
It descends to the quotient, and the resolution is crepant since the singularities are of type $A_1$. Thus
\[
 \omega_X\simeq f^*(\omega_C\otimes L).
\]
The bundle on $C$ has degree $4g-4>0$, so $K_X$ is nef and $\kappa(X)=1$. In particular $X$ is minimal.

By Proposition~\ref{prop:double-quotient-ring} the $(a,b)$-piece is
$H^0(C,\omega_C^{a-b}\otimes P^{-b})$.
If $a<b$ the degree is negative, and if $a=b>0$ the bundle is nontrivial of degree zero since $P$ has infinite order. Thus every nonzero piece of positive total degree satisfies $a-b\ge1$.
For $a+b=m\ge2$ and $a>b$, Riemann--Roch gives
$h^0(C,\omega_C^{a-b}\otimes P^{-b})=(2(a-b)-1)(g-1)$, since $P^b$ is nontrivial when $a-b=1$.
Summing over $0\le b<m/2$ gives
\[
 h_m(X)=(g-1)\frac{m(m+1)}2\qquad(m\ge2).
\]
Thus $h_m(X)$ grows quadratically and $\sigma(X)=1$.

In particular, for every $b\ge1$ the piece of bidegree $(b+1,b)$ has dimension $g-1>0$.
Let $R_+(X)=\bigoplus_{m>0}R_m(X)$. Since products of positive-degree elements have $a-b\ge2$ in every nonzero component, the direct sum of these pieces injects into $R_+(X)/R_+(X)^2$.
This quotient is therefore infinite-dimensional, so $R(X)$ is not finitely generated.
\end{proof}

\begin{remark}\label{rem:kappa1}
Over an uncountable algebraically closed field of characteristic different from two, the construction works for every smooth projective curve $C$ of genus $g\ge2$.
Fix a reduced effective divisor $D_0$ of degree $4g-5$ and put $D=D_0+p$ for $p\in C\setminus\Supp(D_0)$.
The map $p\mapsto\OO_C(D_0+p)\otimes\omega_C^{-2}$ is a translate of the Abel--Jacobi embedding, so distinct choices of $p$ give distinct points of $\Pic^0(C)$.
There are uncountably many such choices and only countably many torsion points, so we can choose $p$ for which $\OO_C(D)\otimes\omega_C^{-2}$ has infinite order.
Since multiplication by two on the Jacobian is surjective, we can take a square root $P$ of this line bundle.
Then $P$ has infinite order and $D\in|(\omega_C\otimes P)^2|$.
In genus two this gives examples with just four singular fibres.

In characteristic two, replacing the double cover by a cyclic triple cover and $[-1]$ by an automorphism of order three gives examples with $\kappa(X)=\sigma(X)=1$ over every uncountable algebraically closed field \cite[Subsection~6.2]{Companion}.

Over $\overline{\mathbb F}_p$ every point of the Jacobian is torsion, so neither construction provides the required $P$.
For infinitely many primes $p$, reductions of quaternionic Shimura surfaces give examples over $\overline{\mathbb F}_p$ with $K_X$ ample and $R(X)$ not finitely generated \cite[Subsection~6.4]{Companion}.
\end{remark}

\end{document}